\documentclass[11pt,a4paper]{article}
\usepackage{geometry}
\usepackage[pagebackref=true]{hyperref}
\usepackage{amsmath,amssymb,amsthm}
\usepackage{newtxtext,newtxmath}
\usepackage{microtype,enumitem,tikz}

\renewcommand*\backref[1]{\ifx#1\relax \else \mbox{\textcolor{gray}{$\uparrow$ #1}} \fi}

\hypersetup{
	colorlinks,
	citecolor=blue,
	filecolor=black,
	urlcolor=black
}

\title{A Parallel Body Criterion for the Christoffel--Minkowski Problem}
\author{Fabian Mussnig and Jacopo Ulivelli}
\date{}
\newcommand{\paperkeywords}{Christoffel--Minkowski problem, intermediate area measure, mixed volume, parallel body, variational method}
\makeatletter
\hypersetup{
  pdftitle={A parallel body criterion for the Christoffel-Minkowski problem},
  pdfauthor={\@author},
  pdfkeywords={\paperkeywords}
}
\renewcommand{\maketitle}{
  \begin{center}
    {\Large\bfseries \@title\par}
    \medskip
    {\large \@author\par}
    \begingroup
      \renewcommand{\thefootnote}{}
      \renewcommand{\@makefntext}[1]{\noindent##1}
      \footnotetext[0]{\scriptsize
        \emph{Keywords:} \paperkeywords.\par
        \noindent\emph{2020 Mathematics Subject Classification:} Primary 52A39, Secondary 52A20, 52A40.}
    \endgroup
  \end{center}
}
\makeatother

\numberwithin{equation}{section}
\newtheorem{theorem}{Theorem}[section]
\newtheorem{corollary}{Corollary}[section]
\setlist[enumerate,1]{label=\textup{(\roman*)},ref=\textup{(\roman*)}, leftmargin=2.8em,topsep=4pt,itemsep=3pt,parsep=0pt}
\newcommand{\Rn}{\mathbb{R}^n}
\newcommand{\Sn}{\mathbb{S}^{n-1}}
\newcommand{\Kn}{\mathcal{K}^n}
\newcommand{\dd}{\,\mathrm{d}}
\DeclareMathOperator{\vol}{vol}
\DeclareMathOperator{\supp}{supp}
\DeclareMathOperator{\lin}{span}
\newcommand{\ip}[2]{\langle #1,#2\rangle}
\newcommand{\Sj}[1]{S_j(#1,\cdot)}
\newcommand{\V}{\mathcal{V}}
\newcommand{\Vj}{\V_j}
\newcommand{\Vjp}{\V_{j+1}}
\newcommand{\SC}{S_{\boldsymbol{C}}}
\newcommand{\VC}{V_{\boldsymbol{C}}}
\newcommand{\rootexp}{\frac{1}{j+1}}
\newcommand{\dualexp}{\frac{j}{j+1}}

\begin{document}

\maketitle

\begin{abstract}
A variational characterization of the solvability of the Christoffel--Minkowski problem is given. This is based on a comparison between dilations and parallel sets of the optimizer of a function depending on the given measure.
\end{abstract}

\section{Introduction}
Consider the family $\Kn$ of \textit{convex bodies} in $\Rn$, that is, of nonempty compact convex subsets of $\Rn$. Given $K,L\in\Kn$, we denote by $K+L$ their \textit{Minkowski sum}. The \textit{surface area measure} $S_{n-1}(K,\cdot)$ of a convex body $K$ is a Borel measure on the unit sphere $\Sn$ and is characterized by the relation
\[
  \lim_{t\to 0^+}\frac{\vol_n(K+t\,L)-\vol_n(K)}{t}
    =\int_{\Sn}h_L(u)\dd S_{n-1}(K,u),\qquad L\in\Kn.
\]
Here $\vol_n$ is the $n$-dimensional Lebesgue measure, and $h_L(u)=\max_{x\in L}\ip{x}{u}$ is the \textit{support function} of $L$.

Given a finite Borel measure $\mu$ on $\Sn$, under which conditions does there exist a convex body $K$ such that
\[
  S_{n-1}(K,\cdot)=\mu\,?
\]
This is the classical \textit{Minkowski problem}~\cite{Minkowski_1897,Minkowski}, whose solution is by now well established (see, for example, \cite[Chapter~9]{BFR} or \cite[Chapter~8]{Schneider}).

By polarization, the surface area measure gives rise to the \textit{area measures} $S_j(K,\cdot)$ appearing in the expansion
\[
  S_{n-1}(K+\,t B^n,\cdot)=\sum_{j=0}^{n-1}\binom{n-1}{j}
    t^{n-1-j}S_j(K,\cdot),\qquad t\geq 0,
\]
where $B^n$ is the Euclidean unit ball and $S_0(K,\cdot)=S_{n-1}(B^n,\cdot)$ is the usual spherical Lebesgue measure on $\Sn$. The same question as above can now be asked for $S_j$, $1\leq j\leq n-2$. The case $j=1$ is known as the \textit{Christoffel problem}. It goes back to Christoffel~\cite{Christoffel} in dimension three and was solved in arbitrary dimensions by Firey~\cite{Firey68} and Berg~\cite{Berg}. See also \cite{GW_92,GYY,LWW,Schneider_Christoffel}.

The intermediate cases have kept (convex) geometers busy for quite some time. More precisely, given $j\in\{2,\ldots,n-2\}$, the problem of finding necessary and sufficient conditions on a given Borel measure $\mu$ on $\Sn$ such that
\begin{equation}\label{eq:CM}
  \Sj{K}=\mu
\end{equation}
for some convex body $K\in\Kn$ is known as the \textit{Christoffel--Minkowski problem}. A milestone in this direction was the sufficient condition of Guan and Ma~\cite{GM} for measures with smooth positive densities. We also mention the subsequent work of Guan, Lin, and Ma~\cite{GLM} on prescribed Weingarten curvature and of Guan, Ma, and Zhou~\cite{GMZ} on admissible solutions. Further notable results include \cite{BIS,GW_14,STW}.

A special case is that of $\operatorname{SO}(n-1)$-invariant measures, that is, measures invariant under rotations about a fixed axis. A first result in this direction was obtained by Firey~\cite{Firey} under additional regularity assumptions on the density. More recently, Brauner, Hofst\"atter, and Ortega-Moreno~\cite{BHO} and shortly afterward the authors~\cite{MU} obtained independent proofs for the necessary and sufficient conditions for $\operatorname{SO}(n-1)$-invariant measures without further regularity assumptions, thus fully settling this case.

For centered measures whose support spans $\Rn$, we provide a variational characterization of the conditions under which the Christoffel--Minkowski problem admits a solution. That is, we characterize solvability of \eqref{eq:CM} in terms of an auxiliary maximization problem involving parallel bodies. Our method also provides an alternative route for the solutions of the classical Minkowski and Christoffel problems, giving a common treatment for the problem \eqref{eq:CM} in the whole range $j \in \{ 1,\dots,n-1\}$. While for the case $j=1$ our characterization takes a different form from that in \cite{Berg, Firey68}, for $j=n-1$ it reduces precisely to the standard formulation of Minkowski's existence theorem, thereby providing a new blueprint for the proof of the latter which circumvents the need of an Aleksandrov-type lemma. More on this in Section~\ref{sec:minkowski}.

\medskip

We denote by $V$ the mixed volume (see Section~\ref{sec:preliminaries}) and write $\V_i(K)=V(K[i],B^n[n-i])$ for $1\leq i\leq n$ and $K\in\Kn$, where square brackets indicate repetitions. Up to a dimensional factor, this is the usual $i$th intrinsic volume of $K$ and coincides with the quermassintegral with index $n-i$ of $K$. The particular choice of normalization will simplify some expressions along the way. Denoting by $o\in\Rn$ the origin, we call $\mu$ \emph{centered} if $\int_{\Sn}u\dd\mu(u)=o$ and \emph{spanning} if $\lin(\supp\mu)=\Rn$. The latter is equivalent to requiring that $\mu$ is not concentrated on any great subsphere of $\Sn$. Given $K\in\Kn$, we define its \emph{$\mu$-cost} by
\begin{equation}
\label{eq:mu-cost}
  m_\mu(K)=\int_{\Sn}h_K\dd\mu.
\end{equation}
For centered $\mu$, $m_\mu$ is translation invariant. Moreover, $m_\mu(B^n)=\mu(\Sn)$.

For $t\geq 0$, the \textit{outer} and \textit{inner parallel} sets of $K$ are given by
\[
  K_t=K+t\,B^n,\qquad K_{-t}=\{x\in\Rn:x+t\,B^n\subseteq K\}.
\]
For a centered spanning probability measure $\mu$, we now set
\begin{equation}\label{eq:F}
  F_\mu(t)=\sup_{m_\mu(K)\leq 1} \Vjp(K_t), \qquad -1\leq t<\infty,
\end{equation}
where we put $\Vjp(\emptyset)=0$. Notice that the constraint on $K$ is independent of $t$.

As we will see in Section~\ref{sec:maximizer}, the maximum in \eqref{eq:F} at $t=0$ is attained by a body $H_\mu$, and it is unique up to translations, whether or not \eqref{eq:CM} has a solution for the given measure $\mu$.

\begin{theorem}\label{thm:main}
Let $n\geq 2$ and $j\in\{1,\ldots,n-1\}$. If $\mu$ is a centered spanning probability measure on $\Sn$, then $F_\mu^{1/(j+1)}$ is concave on $[-1,\infty)$. Moreover, the following assertions are equivalent.
\begin{enumerate}
  \item\label{it:exists} There exists $K\in\Kn$ such that $\Sj{K}=\mu$.
  \item\label{it:convex} The function $F_\mu$ is convex on $[-1,\infty)$.
  \item\label{it:diff} The function $F_\mu$ is differentiable at $0$.
  \item\label{it:monotone} The function $t\mapsto F_\mu(t)/(1+(j+1)t)$ is nondecreasing on $[0,\infty)$.
  \item\label{it:c1} The function $F_\mu$ is continuously differentiable on $(-1,\infty)$.
\end{enumerate}
If these conditions hold, all solutions of \eqref{eq:CM} are translates of
\begin{equation}\label{eq:solution}
  \big(nF_\mu(0)\big)^{-1/j}H_\mu.
\end{equation}
\end{theorem}

Note that for a centered spanning measure $\nu$ of total mass $a>0$, we may apply Theorem~\ref{thm:main} to $\mu=\nu/a$ and multiply \eqref{eq:solution} by $a^{1/j}$, since $\Sj{cK}=c^j\Sj{K}$ for every $c>0$ and $K\in\Kn$.

We furthermore want to emphasize that the maximization problem in \eqref{eq:F} at $t=0$ can be formulated as an infinite-dimensional convex optimization problem. Indeed, identifying convex bodies with their support functions, which form a convex cone in $C(\mathbb S^{n-1})$, and considering that the constraint $m_\mu(K)\leq1$ is linear in $h_K$, the set of admissible support functions is convex. Moreover, taking the $(j+1)$th root of the objective functional leaves the maximizers unchanged. By the general Brunn–Minkowski inequality (see \eqref{eq:BM} below), the functional
\[
h_K\mapsto \Vjp(K)^{\rootexp}
\]
is concave. We are thus maximizing a concave functional over a convex subset of a vector space.

\subsection*{A geometric explanation}
Let us elaborate on a more intuitive explanation of Theorem~\ref{thm:main}, which is, as we shall see in Section \ref{sec:variation}, at the heart of the characterization. Let $\mu$ be as in Theorem~\ref{thm:main} and assume, by translation invariance, that $H_\mu$ contains the origin. As we will show in Section~\ref{sec:maximizer},
\[
  m_\mu(H_\mu)=1\quad\text{and}\quad F_\mu(0)=\Vjp(H_\mu)>0.
\]
Solving \eqref{eq:CM} is equivalent to testing the two measures in \eqref{eq:CM} against all test functions in $C(\Sn)$, a procedure which we will show equivalent to testing the growth of $\Vjp$ along the parallel enlargement $H_\mu+t\,B^n$ and the dilation $(1+t)\,H_\mu$. Given $t>0$, the displacements $t$ and $t h_{H_\mu}(u)$ have the same $\mu$-average, that is,
\[
  m_\mu(H_\mu+t\,B^n)=m_\mu((1+t)\,H_\mu)=1+t.
\]
By homogeneity, $(1+t)\,H_\mu$ is optimal at $\mu$-cost $1+t$. Comparing the two corresponding gains for $\Vjp$, we obtain
\begin{equation}\label{eq:ratio}
  \lim_{t\to 0^+}
  \frac{\Vjp(H_\mu+t\,B^n)-\Vjp(H_\mu)}{\Vjp((1+t)\,H_\mu)-\Vjp(H_\mu)}
  =\frac{\Vj(H_\mu)}{\Vjp(H_\mu)}\leq 1.
\end{equation}

\begin{figure}[ht!]
  \centering
  \begin{tikzpicture}[x=1.12cm,y=1.12cm,semithick,font=\small]
    \foreach \x in {0,5.35}{
      \begin{scope}[xshift=\x cm]
        \draw[thin,fill=black!8] (-1.5,-.6) rectangle (1.5,.6);
        \draw[thin] (0,.6) -- (0,0) -- (1.5,0);
        \fill (0,0) circle (1pt) node[below left,inner sep=1pt] {$o$};
      \end{scope}
    }
    \draw (-1.5,-1.1) -- (1.5,-1.1) arc (-90:0:.5) -- (2,.6)
      arc (0:90:.5) -- (-1.5,1.1) arc (90:180:.5) -- (-2,-.6)
      arc (180:270:.5) -- cycle;
    \draw[thin,<->] (0,.6) -- node[right] {$t$} (0,1.1);
    \draw[thin,<->] (1.5,0) -- node[above] {$t$} (2,0);
    \node[below] at (0,-1.16) {$H_\mu+t\,B^n$};
    \begin{scope}[xshift=5.35cm]
      \draw (-2.25,-.9) rectangle (2.25,.9);
      \draw[thin,<->] (0,.6) -- node[right,inner sep=1.5pt] {\footnotesize $bt$} (0,.9);
      \draw[thin,<->] (1.5,0) -- node[above] {$at$} (2.25,0);
      \node[below] at (0,-1.16) {$(1+t)\,H_\mu$};
    \end{scope}
  \end{tikzpicture}
  \caption{Visual comparison of the parallel enlargement and dilation of $H_\mu$, represented as the centered gray rectangle with side-lengths $2a$ and $2b$.}
  \label{fig:sets}
\end{figure}
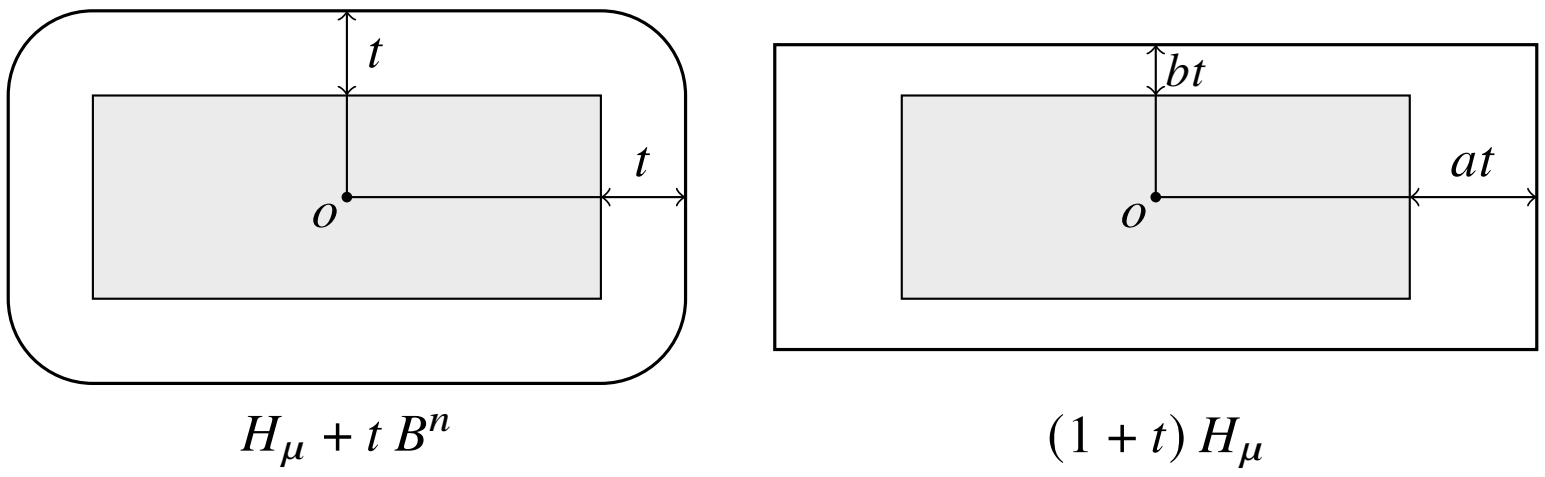

\begin{samepage}
Theorem~\ref{thm:main} thus has the following geometric interpretation.
\begin{quote}\itshape
\begin{center}
    The measure $\mu$ is a $j$th area measure if and only if $\Vjp$ grows \\ equally fast under uniform thickening and dilation of $H_\mu$ at first order.
\end{center}
\end{quote}
\end{samepage}
Indeed, we will see that
\begin{equation}\label{eq:derivatives}
  F_\mu'(0^-)=(j+1)\Vjp(H_\mu),\qquad F_\mu'(0^+)=(j+1)\Vj(H_\mu).
\end{equation}
Thus the limit in \eqref{eq:ratio} is the ratio of the right and left derivatives of $F_\mu$ at $0$. Establishing existence of a solution to \eqref{eq:CM} therefore boils down to finding a maximizer $H_\mu$ and verifying whether
\[
\Vj(H_\mu)=\Vjp(H_\mu).
\]
A precise explanation of this idea will be the content of Section \ref{sec:variation}. 

\subsection*{Further contributions and the variational approach}
Concerning the case $j=n-1$, that is, the classical Minkowski problem, a finite-dimensional version of the optimization in \eqref{eq:F} at $t=0$ appeared in the work by Gardner and Milanfar \cite{GaMi}.

\medskip

For the cases $j \in \{ 2, \dots, n-2\}$, in their survey \emph{Minkowski problems for geometric measures}, Huang, Yang, and Zhang~\cite{HYZ} ask whether the variational proof of the Minkowski existence theorem can be adapted to the Christoffel--Minkowski problem. To explain how this question leads to \eqref{eq:F}, let us first go back to the smooth case.

A local existence theorem of Zhang~\cite[Theorem~6.8]{Zhang} applies, in particular, to all even densities sufficiently close to $1$ in $C^\alpha(\Sn)$, $0<\alpha<1$. Here densities are taken with respect to the spherical Lebesgue measure on $\Sn$. For a centered measure with a smooth positive density $f$, Guan, Ma, and Zhou~\cite{GMZ} showed that the associated Hessian equation always has an admissible solution. The crucial question is when the equation has a solution that is also a support function. By the condition of Guan and Ma~\cite{GM}, it suffices that $f^{-1/j}$ itself is a support function, where we remark that Sheng, Trudinger, and Wang~\cite{STW} showed that the additional deformation hypothesis in~\cite{GM} is redundant. Furthermore, as reported in~\cite{HYZ}, Andrews and Ma~\cite{AM} also obtained this result in unpublished work.

For the related $L_p$ problem, we mention the work of Hu, Ma, and Shen~\cite{HMS} and of Guan and Xia~\cite{GX}. Guan and Xia asked whether one could estimate the principal radii of curvature from below without using the constant rank theorem. Ivaki~\cite{Ivaki} gave a partial answer by obtaining such an estimate along a normalized curvature flow for $p\geq j+1$ under a strict convexity assumption on the data. The range $1<p<j+1$ was treated by Zhang \cite{RZhang}. The flows treated in these last two works already closely resembled the approach of the solution presented in this note.

Bryan, Ivaki, and Scheuer gave a viscosity proof of the full rank theorem of Guan and Ma in~\cite{BISrank} and a parabolic proof of the corresponding existence theorem in~\cite{BIS}. The latter work is of particular interest to us. In our notation, their flow preserves $\Vjp$ and decreases $m_\mu$ unless the $j$th area measure of the evolving body is proportional to $\mu$ (see~\cite[Lemma~4.1]{BIS}).

In fact, the variational problem underlying our approach was already suggested in~\cite{BIS}. Allowing also convex bodies with empty interior and taking $\mu$ as in Theorem~\ref{thm:main}, the minimization problem proposed there amounts, by homogeneity, to
\[
  \min_{\substack{K\in\Kn\\\Vjp(K)>0}}
  \frac{m_\mu(K)}{\Vjp(K)^{1/(j+1)}}
  = F_\mu(0)^{-1/(j+1)}.
\]
As we will see in Section~\ref{sec:maximizer}, the corresponding maximization problem in \eqref{eq:F} at $t=0$ always admits a solution, and it is unique up to translations. The question is then under which conditions a suitable dilate of this maximizer solves \eqref{eq:CM}.

This is where we circle back to the issue pointed out by Huang, Yang, and Zhang~\cite{HYZ}. In the classical Minkowski problem, Aleksandrov's variational formula for volume gives a two-sided derivative under perturbations via Wulff shapes. For intermediate area measures, the corresponding one-sided derivatives need not agree. In the positive direction, the usual first variation of $\Vjp$ under Minkowski addition, together with the maximality of $H_\mu$, only yields the inequality
\[
  \int_{\Sn}h_L\dd S_j(H_\mu,\cdot)
  \leq n\Vjp(H_\mu)\int_{\Sn}h_L\dd\mu,
  \qquad L\in\Kn.
\]
Equality for every $L\in\Kn$ would give the desired solution up to a dilation.

Our observation is that it suffices to have equality for a single test body, namely the Euclidean unit ball. Indeed, if the inequality were strict for some $L$, then it would remain strict for $\vartheta L$ whenever the rotation $\vartheta$ is sufficiently close to the identity. Averaging over all rotations would then imply strict inequality for a ball. Note that only the test body $L$ is rotated, and no symmetry of $\mu$ or $H_\mu$ is required. This is also how parallel sets enter the problem. By \eqref{eq:derivatives}, equality for $L=B^n$ amounts precisely to differentiability of $F_\mu$ at zero.

\medskip

Lastly, we note that shortly after the first preprint of this manuscript appeared, a breakthrough was achieved by Xi in~\cite{Xi}, extending the variational theory of mixed volumes and providing further insight also for mixed Christoffel--Minkowski problems. On this latter topic, in Section \ref{sec:mixed}, we explain how to approach it by extending the proof of Theorem \ref{thm:main} with only minor modifications.

\subsection*{AI disclosure statement}
The mathematical content of this manuscript was developed with the help of AI tools. First prompts with GPT-6 Astra date back to September 2026 and investigated various approaches to the Christoffel--Minkowski problem, using the authors' previous results for bodies of revolution as a benchmark. Initial strategies concentrated on first moments, symmetrizations, Kubota-type formulas, projections, 1-parameter families, and cyclical monotonicity. While many counterexamples were found, on September 21 a first version of a variational principle in an optimization formulation was obtained that, at its core, used the same mechanisms as those used in the solution presented here. However, it was still missing inner parallel bodies and was deemed unsatisfactory at the time. Recent progress in AI tools led the authors to explore new approaches. Several ideas were tested until the parallel body criterion presented in this manuscript took form with the aid of GPT-6.3 Astra on December 12, which was then checked and reshaped by the authors. Shortly after uploading a first preprint to arXiv, the authors realized on December 15 that the proof could be generalized to the mixed problem, and made a further minor refinement to the proof, with GPT assisting them in implementing the necessary adjustments. As the previous lines show, a substantial number of hints were already present in the literature and likely pointed to the result presented in this note. In addition to the above, Grammarly and DeepL helped with minor linguistic improvements. The authors take full responsibility for the content of this article (although they believe that this phrase has lost its significance by now).

\section{Preliminaries}
\label{sec:preliminaries}
For background on convex geometry, we refer to Schneider's book~\cite{Schneider}. All measures are finite nonnegative Borel measures unless otherwise stated. We denote by $\kappa_i$ the volume of the Euclidean unit ball in $\mathbb R^i$.

\medskip

We use that for $K,L\in\Kn$ and $a,b\geq 0$, $h_{a\,K+b\,L}=a\,h_K+b\,h_L$. Moreover, $K\subseteq L$ if and only if $h_K\leq h_L$. In addition, $\|h_K-h_L\|_\infty$ is the \textit{Hausdorff distance} between $K$ and $L$. Based on these simple facts, it is easy to see that $m_\mu$ (recall its definition in \eqref{eq:mu-cost}) is continuous, monotone under set inclusion, and linear with respect to Minkowski addition and nonnegative dilations.

The \textit{mixed volume} $V\colon(\Kn)^n\to[0,\infty)$ is the unique symmetric map such that
\[
\vol_n(a_1\, K_1+\cdots + a_m \, K_m)=\sum_{i_1,\ldots,i_n=1}^m a_{i_1}\cdots a_{i_n} V(K_{i_1},\ldots,K_{i_n}),
\]
for every $m\in\mathbb{N}$, $a_1,\ldots,a_m\geq 0$, and $K_1,\ldots,K_m\in\Kn$. It is multilinear, continuous, monotone, and translation invariant in each argument, satisfying $V(K[n])=\vol_n(K)$. In this note, we use the functionals $\Vj(K)=V(K[j],B^n[n-j])$. We also use the same symbol for the polarization of $\Vj$ and obtain
\[
  \Vj(K_1,\ldots,K_j)=V(K_1,\ldots,K_j,B^n[n-j]).
\]
In particular, $\Vj(K[j])=\Vj(K)$ and $\Vj(B^n)=\kappa_n$. By multilinearity,
\begin{equation}\label{eq:polynomial}
  \Vjp(K+t\,L)=\sum_{i=0}^{j+1}\binom{j+1}{i}t^i
     \Vjp(K[j+1-i],L[i])
\end{equation}
for every $K,L\in\Kn$ and $t\geq 0$. We also recall that, for $1\leq j\leq n$ and $K \in \Kn$, $\Vj(K)>0$ if and only if $K$ has a dimension greater than or equal to $j$.

\medskip

Polarizing the first variation of volume at $K+tB^n$ in the direction $L$ gives
\begin{equation}\label{eq:representation}
  \frac1n\int_{\Sn}h_L(u)\dd S_j(K,u)=\Vjp(K[j],L).
\end{equation}
Thus $\Sj{K}$ is centered, as we see by taking $L$ to be a singleton. For $L=B^n$ and $L=K$, respectively, we furthermore obtain
\begin{equation}\label{eq:mass}
  S_j(K,\Sn)=n\Vj(K)\quad \text{and}\quad \int_{\Sn} h_K(u)\dd S_j(K,u)=n\Vjp(K).
\end{equation}

We will also make use of the \textit{general Brunn--Minkowski inequality}
\begin{equation}\label{eq:BM}
  \Vjp(K+L)^{\rootexp}\geq \Vjp(K)^{\rootexp}+\Vjp(L)^{\rootexp}
\end{equation}
for $K,L\in\Kn$ (see, for example, \cite[Theorem~7.4.5]{Schneider}; see also \cite{Gardner}). Assuming in addition that $\dim K,\dim L\geq j+1$, equality holds if and only if $L=x+cK$ for some $x\in\Rn$ and $c>0$ (see \cite[Theorem~7.6.9]{Schneider}). Replacing $L$ by $t\,L$ in \eqref{eq:BM}, we also have equality at $t=0$. For $\dim K\geq j+1$, comparing right derivatives in $t$ at $0$ and using \eqref{eq:polynomial}, we obtain
\begin{equation}\label{eq:Minkowski}
  \Vjp(K[j],L)\geq \Vjp(K)^{\dualexp}\Vjp(L)^{\rootexp}.
\end{equation}
If also $\dim L\geq j+1$, the equality cases are the same as in \eqref{eq:BM}. In fact, equality in \eqref{eq:Minkowski} means that the line $t\mapsto\Vjp(K)^{\rootexp}+t\Vjp(L)^{\rootexp}$ is tangent at zero to the graph of $t\mapsto\Vjp(K+t\,L)^{\rootexp}$. By concavity, the graph lies below this line and, by \eqref{eq:BM}, it lies above it.

\medskip

Finally, let $\rho$ be a finite signed Borel measure on $\Sn$ and write $\rho(f)=\int_{\Sn} f \dd\rho$ for $f\in C(\Sn)$. A special case of \cite[\S\,4.1, Proposition~1.1]{KR} shows that
\begin{equation}
	\label{eq:KR}
	\rho(h_L)\geq 0\ \text{for every }L\in\Kn
	\quad\text{and}\quad \rho(h_{B^n})=0
	\qquad\Longrightarrow\qquad \rho\equiv0.
\end{equation}
This is also straightforward to verify directly, since the conditions together with rotational averaging show that $\rho(h_L)=0$ for every $L\in\Kn$. Since differences of support functions are dense in $C(\Sn)$, the result follows.

\section{Proof of Theorem~\ref{thm:main}}
\label{sec:proof}
Throughout the proof, let $\mu$ be as in Theorem~\ref{thm:main}. Since $\mu$ is centered, we may translate each $K$ in \eqref{eq:F} to contain the origin.

\subsection{The maximizer at \texorpdfstring{\boldmath$t=0$}{t=0}}
\label{sec:maximizer}
We begin by showing that the family $\mathcal{C}_\mu=\{K\in\Kn:o\in K,\ m_\mu(K)\leq 1\}$ is compact. For this, let
\[
  \delta=\min_{v\in\Sn}\int_{\Sn}\max\{0,\ip{u}{v}\}\dd\mu(u)
        =\frac12\min_{v\in\Sn}\int_{\Sn}|\ip{u}{v}|\dd\mu(u),
\]
where we used once more that $\mu$ is centered. The last integral is continuous in $v$ and can vanish only if $\supp\mu\subseteq v^\perp$. Since $\mu$ is spanning, $\delta>0$. Hence, given $K\in\Kn$ and $x,y\in K$, it follows from the monotonicity of $m_\mu$ that
\[
  m_\mu(K)\geq m_\mu([x,y])=m_\mu([o,y-x])=\int_{\Sn} \max\{0,\ip{u}{y-x}\} \dd\mu(u) \geq\delta|x-y|.
\]
Thus $m_\mu(K)\geq\delta\operatorname{diam}(K)$, where $\operatorname{diam}(K)$ is the diameter of $K$. Hence $m_\mu(K)=0$ if and only if $K$ is a singleton, and every $K\in\mathcal {C}_\mu$ must be a subset of $\delta^{-1}B^n$. Since $m_\mu$ is continuous, $\mathcal{C}_\mu$ is closed, and thus, compactness follows from the Blaschke selection theorem (see, for example, \cite[Theorem 1.8.7]{Schneider}).

\medskip

Next, by continuity, the supremum
\begin{equation}
\label{eq:M}
M=F_\mu(0)=\sup \{\Vjp(K): K\in\mathcal{C}_\mu\}
\end{equation}
is attained. Since $\mu$ is a probability measure, we have $m_\mu(B^n)=1$, and thus $M\geq\Vjp(B^n)=\kappa_n>0$. In particular, every maximizer has dimension at least $j+1$. Furthermore, each maximizer's $\mu$-cost is $1$, as otherwise a suitable dilation would give a larger value.

Suppose now that $H_0$ and $H_1$ are two maximizers. Since the cost of $A=(H_0+H_1)/2$ is again $1$, it follows from the definition of $M$ as a supremum together with \eqref{eq:BM} that
\[M^{\rootexp}\geq\Vjp(A)^{\rootexp} \geq\tfrac12 M^{\rootexp}+\tfrac12 M^{\rootexp}=M^{\rootexp}.\]
Thus, the equality cases of \eqref{eq:BM} imply that $H_1=x+cH_0$ for some $x\in\Rn$ and $c>0$. Using that $\mu$ is centered and $m_\mu$ is linear, we now have
\[
1=m_\mu(H_1)=m_\mu(c\,H_0)=cm_\mu(H_0)=c,
\]
which implies that the maximizers $H_0$ and $H_1$ are translates. We conclude that the maximum in \eqref{eq:F} at $t=0$ is attained and is unique up to translations. In the following, we fix such a maximizer $H_\mu\in\mathcal{C}_\mu$.

\subsection{First variations}
\label{sec:variation}
Now that we have established its existence, in the next step we ask when a suitable dilate of $H_\mu$ solves \eqref{eq:CM}. By homogeneity, together with the considerations above, the maximum of $\Vjp(K)$ over all $K\in\Kn$ of $\mu$-cost $c>0$ is $c^{j+1}M$. Taking the derivative at $c=1$ gives $\lambda=(j+1)M$. Mirroring the classical variational approach to the Minkowski problem (dating back to the solution by Aleksandrov \cite{Aleksandrov}), we consider the Lagrangian
\[
\mathcal L(K,\gamma)=\Vjp(K)-\gamma m_\mu(K)
\]
for $K\in\Kn$ and $\gamma\in\mathbb{R}$. Evaluating $\mathcal{L}$ on dilations of the maximizer $H_\mu$, we see that $\mathcal L(c\,H_\mu,\gamma)=c^{j+1}M-\gamma c$ is stationary at $c=1$ precisely for $\gamma=\lambda$. Thus, if a Lagrange multiplier associated with the constraint $m_\mu(K)=1$ exists, then, by considering dilations of $H_\mu$, it must be $\lambda=(j+1)M$.

\medskip

Next, recall that the support functions of convex bodies form a cone. Given $L\in\Kn$, we may thus add $sh_L$ to $h_{H_\mu}$ for $s>0$ to obtain a new support function, whereas $h_{H_\mu}-sh_L$ need not be a support function, however small $s$ may be. Since the $\mu$-cost of $(H_\mu+s\,L)/(1+sm_\mu(L))$ is $1$, it follows from \eqref{eq:M} together with homogeneity that
\[
  \Vjp(H_\mu+s\,L)\leq M(1+sm_\mu(L))^{j+1}=\Vjp(H_\mu)(1+sm_\mu(L))^{j+1}
\]
for every $s\geq 0$, and we note that we have equality at $s=0$. Taking right derivatives in $s$ at $0$ and using \eqref{eq:polynomial} and \eqref{eq:representation}, we obtain
\begin{equation}\label{eq:firstvariation}
  \frac{j+1}{n}\int_{\Sn}h_L(u)\dd S_j(H_\mu,u)=(j+1)\Vjp(H_\mu[j],L)
  \leq(j+1)\Vjp(H_\mu)\int_{\Sn}h_L\dd\mu.
\end{equation}
Introducing the signed measure $\rho=nM\mu-\Sj{H_\mu}$, we may write \eqref{eq:firstvariation} in terms of the Lagrangian as
\[
  \left.\frac{\mathrm d}{\mathrm ds}\right|_{s=0+}\mathcal L(H_\mu+s\,L,\lambda)
  =\frac{j+1}{n}\int_{\Sn}h_L(u)\dd S_j(H_\mu,u)-(j+1) M m_\mu(L)=  -\frac{j+1}{n}\rho(h_L)\leq 0.
\]

Thus $\rho(h_L)\geq 0$ for every $L\in\Kn$, and \eqref{eq:mass} gives $\rho(h_{H_\mu})=0$. We claim that equality in \eqref{eq:firstvariation} for $L=B^n$ already gives equality for every $L\in\Kn$. More precisely,
\begin{equation}\label{eq:defect}
  \eqref{eq:CM}\text{ has a solution}
  \quad\Longleftrightarrow\quad \rho\equiv 0
  \quad\Longleftrightarrow\quad \rho(h_{B^n})=0
  \quad\Longleftrightarrow\quad \Vj(H_\mu)=\Vjp(H_\mu).
\end{equation}
Since $\rho$ is nonnegative on support functions, the middle equivalence is precisely \eqref{eq:KR}. The last one follows from \eqref{eq:mass}, since
\[
  \rho(h_{B^n})=n\big(M-\Vj(H_\mu)\big)=n\big(\Vjp(H_{\mu})-\Vj(H_\mu)\big).
\]
It remains to prove the first equivalence. If $\rho\equiv 0$, we have $\Sj{H_\mu}=nM\mu$ and therefore, by homogeneity, the body in \eqref{eq:solution} solves \eqref{eq:CM}. In particular, \eqref{eq:CM} has a solution.

Conversely, let $K$ solve \eqref{eq:CM}. Since $\mu$ is a probability measure, it follows from \eqref{eq:representation} that $n\Vj(K)=1$, and thus, $\dim K\geq j$. In particular, $K$ is not a singleton and hence $a=m_\mu(K)>0$. By \eqref{eq:mass}, $a=n\Vjp(K)$, so $\dim K\geq j+1$. Considering the dilate $A=K/a$, we now have $m_\mu(A)=1$ and $\Sj{A}=a^{-j}\mu$. Thus,
\[
  n\Vj(A)=a^{-j} n \Vj(K)=a^{-j}= a^{-(j+1)} n \Vjp(K)=n\Vjp(A).
\]
It follows from \eqref{eq:Minkowski} and \eqref{eq:representation} that
\[
  \Vjp(L)^{\rootexp}
  \leq\frac{\Vjp(A[j],L)}{\Vjp(A)^{\dualexp}}
  =\frac{\frac{1}{n}\int_{\Sn} h_L(u) \dd S_j(A,u) }{\Vjp(A)^{\dualexp}}=\Vjp(A)^{\rootexp}m_\mu(L)
\]
for every $L\in\Kn$. Thus $\Vjp(L)\leq\Vjp(A)$ whenever $m_\mu(L)\leq 1$. Since $m_\mu(A)=1$, $A$ is, up to translation, a maximizer in \eqref{eq:M} and hence a translate of $H_\mu$. Consequently,
\[
  \Sj{H_\mu}=\Sj{A}=a^{-j}\mu=nM\mu,
\]
which means that $\rho\equiv 0$. This proves \eqref{eq:defect}.

Note that since $a=(nM)^{-1/j}$, the above also shows that every solution is a translate of \eqref{eq:solution}. We remark that uniqueness up to translations among convex bodies of dimension at least $j+1$ is classical and follows from the Aleksandrov--Fenchel--Jessen theorem (see, for example, \cite[Corollary~8.1.4]{Schneider}).

\subsection{Parallel sets}
\label{sec:parallel}
Next, we establish how the condition $\Vj(H_\mu)=\Vjp(H_\mu)$ is reflected in the behavior of $F_\mu$ at zero. Consider first $0\leq s\leq 1$. We claim that the nonempty sets $K_{-s}$ in \eqref{eq:F} are precisely the convex bodies of $\mu$-cost at most $1-s$. Indeed, if $K_{-s}$ is nonempty, then $K_{-s}+s\,B^n\subseteq K$ and
\[
  m_\mu(K_{-s})+s=m_\mu(K_{-s}+s\,B^n)\leq m_\mu(K)\leq 1.
\]
Conversely, given $L\in\Kn$ with $m_\mu(L)\leq 1-s$, let $K=L+s\,B^n$. This implies $m_\mu(K)\leq 1$ and furthermore $x+s\,B^n\subseteq K$ if and only if $\ip{x}{u}+s\leq h_L(u)+s$ for all $u\in\Sn$, that is, if and only if $x\in L$. Thus $K_{-s}=L$.

The considerations we have just made now show that
\begin{equation}\label{eq:negative}
  F_\mu(-s)=\max_{m_\mu(L)\leq 1-s}\Vjp(L)=(1-s)^{j+1}M.
\end{equation}
For $s<1$, the last equality follows by homogeneity. At $s=1$, every nonempty $K_{-1}$ in \eqref{eq:F} has $\mu$-cost $0$ and hence is a singleton, since $\mu$ is spanning. Note that the empty set also contributes zero. Equation \eqref{eq:negative} furthermore shows that for $0\leq s\leq 1$, $K=(1-s)\,H_\mu+s\,B^n$ is a maximizer in \eqref{eq:F} since $K_{-s}=(1-s)\,H_\mu$. We conclude that $F_\mu$ is convex on $[-1,0]$ and $F_\mu'(0^-)=(j+1)M=\lambda$.

\medskip

Let us now turn to the outer parallel sets. Since $m_\mu(K+t\,B^n)=m_\mu(K)+t$ for $t\geq 0$, the bodies $K_t$ in \eqref{eq:F} are precisely those of cost at most $1+t$ which have $t\,B^n$ as a Minkowski summand. By compactness, $F_\mu(t)$ is the maximum over $K\in\mathcal{C}_\mu$ of the polynomials in \eqref{eq:polynomial} with $L=B^n$. Their coefficients are nonnegative and bounded on $\mathcal{C}_\mu$. Hence $F_\mu$ is convex on $[0,\infty)$ and, for $K\in\mathcal{C}_\mu$ and $0\leq t\leq 1$,
\begin{equation}\label{eq:expansion}
  \Vjp(K_t)=\Vjp(K)+(j+1)t \Vj(K)+R_t(K),
\end{equation}
where $0\leq R_t(K)\leq Ct^2$ for some $C$ independent of $K$ and $t$.

For $0<t\leq 1$, let now $K^{(t)}\in\mathcal{C}_\mu$ be a maximizer in \eqref{eq:F}. Since $K^{(t)}\in\mathcal{C}_\mu$ and $F_\mu$ is nondecreasing by the monotonicity of $\Vjp$ under set inclusion, it follows from \eqref{eq:expansion} that
\[
  0\leq M-\Vjp(K^{(t)})\leq F_\mu(t)-\Vjp(K^{(t)})
       \leq (j+1)t \Vj(K^{(t)})+Ct^2.
\]
Since $\Vj$ is bounded on $\mathcal{C}_\mu$, every limit point of $K^{(t)}$ as $t\to 0^+$ must therefore be a maximizer at $t=0$ and hence a translate of $H_\mu$. By compactness, continuity, and translation invariance, this gives $\Vj(K^{(t)})\to \Vj(H_\mu)$ as $t\to 0^+$.

Considering that $H_\mu\in \mathcal{C}_\mu$, it follows from \eqref{eq:expansion} together with the nonnegativity of $R_t$ that
\[
F_\mu(t)\geq \Vjp((H_\mu)_t) \geq M+(j+1)t \Vj(H_\mu).
\]
Similarly, since $K^{(t)}$ is a maximizer at $t$,
\[
F_\mu(t)=\Vjp((K^{(t)})_t) \leq \Vjp(K^{(t)}) + (j+1)t \Vj(K^{(t)}) + R_t(K^{(t)})\leq M+(j+1)t \Vj(K^{(t)})+ Ct^2.
\]
Combining both inequalities now yields
\[
  (j+1)\Vj(H_\mu)\leq\frac{F_\mu(t)-M}{t}
  \leq (j+1)\Vj(K^{(t)})+Ct.
\]
Letting $t\to 0^+$, we obtain \eqref{eq:derivatives}. In particular, recalling that $\mu$ is a probability measure,
\begin{equation}\label{eq:jump}
  F_\mu'(0^-)-F_\mu'(0^+)
   =(j+1)\big(\Vjp(H_\mu)-\Vj(H_\mu)\big)=\frac{j+1}{n}\rho(h_{B^n})\geq 0.
\end{equation}

To prove the concavity of $F_\mu^{1/(j+1)}$, it is convenient to write both the inner and the outer parallel sets in the form
\[
  K_t=\{x\in\Rn:\ip{x}{u}\leq h_K(u)+t\text{ for every }u\in\Sn\}.
\]
Indeed, for $t\geq 0$ we have $h_{K+t\,B^n}=h_K+t$, whereas for $t<0$ the inequalities amount to $x+(-t)\,B^n\subseteq K$. Hence, for $K,L\in\Kn$, $s,t\geq-1$, and $0<\alpha<1$,
\begin{equation}\label{eq:interpolate}
  (1-\alpha)\,K_s+\alpha\, L_t \subseteq \big((1-\alpha)\,K+\alpha\, L\big)_{(1-\alpha)s+\alpha t},
\end{equation}
even when $s$ and $t$ have opposite signs. We now choose $K$ and $L$ attaining $F_\mu(s)$ and $F_\mu(t)$ with $K_s$ and $L_t$ nonempty, as above. Since the $\mu$-cost of $(1-\alpha)\,K+\alpha\,L$ is at most one, monotonicity of $\Vjp$, \eqref{eq:interpolate}, and \eqref{eq:BM} give
\[
  F_\mu((1-\alpha)s+\alpha t)^{\rootexp}
  \geq (1-\alpha)F_\mu(s)^{\rootexp}+\alpha F_\mu(t)^{\rootexp}.
\]
This proves the first assertion of Theorem~\ref{thm:main}.

\subsection{Conclusion of the proof}
By \eqref{eq:defect} and \eqref{eq:jump}, \ref{it:exists} and \ref{it:diff} are equivalent. Next, we show equivalence of \ref{it:convex} and \ref{it:diff}. If $F_\mu$ is convex, then $F_\mu'(0^-)\leq F_\mu'(0^+)$, so \eqref{eq:jump} gives \ref{it:diff}. Conversely, assuming \ref{it:diff}, and considering that $F_\mu$ is convex on each of the intervals $[-1,0]$ and $[0,\infty)$, we have
\[
  \frac{F_\mu(0)-F_\mu(s)}{-s}
  \leq F_\mu'(0^-)=F_\mu'(0^+)
  \leq\frac{F_\mu(t)-F_\mu(0)}{t}
\]
for every $-1\leq s<0<t$. Thus the chord joining $(s,F_\mu(s))$ and $(t,F_\mu(t))$ passes through or above $(0,F_\mu(0))$. By convexity on each of $[s,0]$ and $[0,t]$, the graph on $[s,t]$ lies on or below this chord, which shows that $F_\mu$ is convex on $[-1,\infty)$, that is \ref{it:convex}.

If \ref{it:diff} holds, the tangent at zero gives $F_\mu(t)\geq (1+(j+1)t) M$ for $t\geq 0$, where we have used \eqref{eq:derivatives}. Thus, for $0\leq s<t$, keeping in mind that $F_\mu$ is convex on $[0,\infty)$,
\[
  F_\mu(s)=F_\mu((1-\tfrac{s}{t})0+\tfrac{s}{t}t)\leq\left(1-\frac{s}{t}\right)M+\frac{s}{t}F_\mu(t)
      \leq\frac{1+(j+1)s}{1+(j+1)t}F_\mu(t),
\]
which proves \ref{it:monotone}. Conversely, \ref{it:monotone} immediately gives $F_\mu(t)\geq (1+(j+1)t)M$ for $t>0$. Hence $F_\mu'(0^+)\geq (j+1)M=F_\mu'(0^-)$, which together with \eqref{eq:jump} yields \ref{it:diff}.

Now assume that \ref{it:convex} holds. Taking $K=B^n$ in \eqref{eq:F} gives $F_\mu(t)\geq\Vjp((1+t)B^n)>0$ for $t>-1$. Thus the concavity of $F_\mu^{1/(j+1)}$ gives
\[
  \frac{F_\mu'(t^-)}{(j+1)F_\mu(t)^{\dualexp}}=(F_\mu^{1/(j+1)})'(t^-)
  \geq(F_\mu^{1/(j+1)})'(t^+)=\frac{F_\mu'(t^+)}{(j+1)F_\mu(t)^{\dualexp}}.
\]
However, since we assume that $F_\mu$ is convex, the reverse inequality also holds, and hence, $F_\mu$ is differentiable on $(-1,\infty)$. The derivative, being monotone and having the intermediate value property, is also continuous, which proves \ref{it:c1}. Finally, \ref{it:c1} clearly implies \ref{it:diff}.\qed

\medskip

Notice that the argument in the above proof shows that $F_\mu$ is always of class $C^1$ on $(0,\infty)$. Together with \eqref{eq:negative}, this implies that $0$ is the only possible point of nondifferentiability in $(-1,\infty)$.

\section{Recovering Minkowski's existence theorem}
\label{sec:minkowski}
Let $j=n-1$. What is special about volume is that, for every $H\in\Kn$ with nonempty interior,
\begin{equation}\label{eq:volume}
  \left.\frac{\mathrm d}{\mathrm dt}\right|_{t=0}\V_n(H_t)=n\V_{n-1}(H),
\end{equation}
where the derivative is taken from both sides. Indeed, the
right derivative follows from \eqref{eq:polynomial}. On the
other hand, applying the coarea formula to the distance
function from the boundary of $H$, we obtain
\[
  \vol_n(H)-\vol_n(H_{-t})
  =n\int_0^t \V_{n-1}(H_{-s})\dd s
\]
for every $t>0$ smaller than the inradius of $H$. The
assertion now follows from the continuity of $\V_{n-1}$. This observation allows us to recover Minkowski's existence theorem as a corollary of Theorem~\ref{thm:main}.
\begin{corollary}[Minkowski]\label{cor:minkowski}
A finite Borel measure on $\Sn$ is the surface area measure of a convex body with nonempty interior if and only if it is centered and spanning. Such a body is unique up to translations.
\end{corollary}
\begin{proof}[Proof of Corollary~\ref{cor:minkowski}]
Let $K\in\Kn$ be a convex body with nonempty interior. We have already seen that $S_{n-1}(K,\cdot)$ is centered. To show that this measure is also spanning, let $r>0$ be such that $K$ contains a translate of $r\,B^n$. Taking $L=[-v,v]$ in \eqref{eq:representation} and using the monotonicity of mixed volumes gives
\[
\int_{\Sn}|\ip{u}{v}|\dd S_{n-1}(K,u)
\geq r^{n-1}\int_{\Sn}|\ip{u}{v}|\dd S_{n-1}(B^n,u)>0
\qquad\text{for every }v\in\Sn,
\]
where we note that $S_{n-1}(B^n,\cdot)$ is the usual spherical Lebesgue measure on $\Sn$. Thus $S_{n-1}(K,\cdot)$ is spanning.

Conversely, let $\nu$ be a centered and spanning Borel measure on $\Sn$, set $a=\nu(\Sn)$, and let $\mu=\nu/a$ be the corresponding probability measure. The maximizer $H_\mu$ in \eqref{eq:F} at $t=0$ satisfies $\V_n(H_\mu)=M\geq\kappa_n$ and has nonempty interior. Keeping this body fixed and writing $G(t)=\V_n((H_\mu)_t)$ for $t\geq -1$, we have
\[
  G(t)\leq F_\mu(t)\quad \text{and}\quad G(0)=F_\mu(0).
\]
Together with \eqref{eq:volume}, this gives
\[
  F_\mu'(0^-)\leq G'(0)=n\V_{n-1}(H_\mu)\leq F_\mu'(0^+).
\]
On the other hand, by \eqref{eq:jump} we also have the reverse inequality between the two one-sided derivatives of $F_\mu$. Hence $F_\mu$ is differentiable at $t=0$. Theorem~\ref{thm:main} and homogeneity now give
\[
  S_{n-1}\bigg(\left(\frac{a}{nM}\right)^{1/(n-1)}H_\mu,\cdot\bigg)=\nu.
\]
This solution has nonempty interior and is unique up to translations.
\end{proof}

The usual variational proof of the Minkowski problem relies on Aleksandrov's lemma (see, e.g., \cite[Lemma 7.5.3]{Schneider}). This strategy characterizes most generalizations of this problem, and often represents a very technical part of finding a solution. The absence of this step in the proof of Corollary~\ref{cor:minkowski} suggests that an improvement of the general strategy should be transferable to further Minkowski-type problems. See, for example, \cite{Colesanti}.

\section{The mixed Christoffel--Minkowski problem}
\label{sec:mixed}

Let $j\in\{1,\ldots,n-1\}$ and let $\boldsymbol{C}=(C_1,\ldots,C_{n-j-1})$ be a fixed family of convex bodies, which will serve as reference bodies throughout the following. We consider the \textit{mixed area measure} 
\[
  \SC(K,\cdot)=S(K[j],C_1,\ldots,C_{n-j-1},\cdot)
\]
for $K\in\Kn$, where $S$ is the polarization of the surface area measure with respect to Minkowski addition. The \textit{mixed Christoffel--Minkowski problem} asks for necessary and sufficient conditions on a given Borel measure $\mu$ on $\Sn$ such that
\begin{equation}
\label{eq:CM_mixed}
  \SC(K,\cdot)=\mu
\end{equation}
for some $K\in\Kn$. Note that for $\boldsymbol{C}=(B^n,\ldots,B^n)$, we have $\SC(K,\cdot)=S_j(K,\cdot)$. Thus, the mixed Christoffel--Minkowski problem generalizes the usual Christoffel--Minkowski problem. However, treating the mixed case is usually significantly harder due to the anisotropy and potential loss of regularity introduced by the reference bodies.

In \cite{BHO}, Brauner, Hofst\"atter, and Ortega-Moreno gave a solution to \eqref{eq:CM_mixed} when $K$ and the reference bodies are coaxial bodies of revolution. Furthermore, in \cite{BHO_disk}, the same authors treated the case $j=1$, in which all reference bodies are disks. Also for $j=1$, Colesanti, Focardi, Guan, and Salani~\cite{CFGS} gave sufficient conditions for the mixed Christoffel problem under additional regularity assumptions. More recently, a weak solution to the mixed Christoffel--Minkowski problem was obtained in \cite{Xi}.

\medskip

A remarkable feature of Theorem~\ref{thm:main} is that it straightforwardly generalizes to the mixed case. Observe that the Euclidean unit ball enters Theorem~\ref{thm:main} both in $\Sj{K}=S(K[j],B^n[n-j-1],\cdot)$ and in $\Vjp(K)=V(K[j+1],B^n[n-j-1])$ (in the definition of $F_\mu(t)$), each with multiplicity $n-j-1$. Essentially, we may now replace the copies of $B^n$ by the reference bodies $\boldsymbol{C}$, leaving $K_t$ unchanged. For this let
\[
\VC(K)=V(K[j+1],C_1,\ldots,C_{n-j-1})
\]
for $K\in\Kn$. As before, we use the same symbol for $\VC$ and its polarization. We will impose the very natural assumption that $\VC(B^n)>0$. Indeed, if this is not the case, meaning if $\VC(B^n)=0$, then monotonicity of mixed volumes shows that $\SC(K,\cdot)$ vanishes for every $K\in\Kn$.

Let now $\mu$ be a centered spanning probability measure on $\Sn$ and define $F_\mu$ by \eqref{eq:F} with $\VC$ in place of $\Vjp$, that is
\[
F_\mu(t)=\sup_{m_\mu(K)\leq 1} \VC(K_t),\qquad -1\leq t<\infty.
\]
For any maximizer $H_\mu$ at $t=0$ (which may not be unique anymore; see below), we have
\begin{equation}
\label{eq:mixed}
  \SC(K,\cdot)=\mu \text{ for some }K\in\Kn
  \quad\Longleftrightarrow\quad
  \VC(H_\mu[j],B^n)=\VC(H_\mu).
\end{equation}
Moreover, $F_\mu^{1/(j+1)}$ is always concave on $[-1,\infty)$ and the conditions in \eqref{eq:mixed} are equivalent to assertions \ref{it:convex}--\ref{it:c1} of Theorem~\ref{thm:main}. If these conditions hold, then the possible solutions $K$ are precisely the bodies $\big(nF_\mu(0)\big)^{-1/j}H_\mu$, where $H_\mu$ now ranges over all maximizers of $F_\mu(t)$ at $t=0$.

\medskip

To show this, we replace $\Sj{K}$, $\Vjp(K)$, and $\Vj(K)$ in the proof of Theorem~\ref{thm:main} by $\SC(K,\cdot)$, $\VC(K)$, and $\VC(K[j],B^n)$, respectively. The analog statements to \eqref{eq:polynomial}--\eqref{eq:mass} follow by multilinearity and the definition of mixed area measures. Similarly, analogs of \eqref{eq:BM} and \eqref{eq:Minkowski} hold, although the treatment of equality cases may change depending on $\boldsymbol{C}$. As in Section~\ref{sec:maximizer}, the maximum $M=F_\mu(0)\geq\VC(B^n)>0$ is attained and every maximizer has $\mu$-cost one. 

Notably, while the maximizers no longer need to be translates of each other, \emph{all maximizers have the same mixed area measure}. To see this, let $H_0$ and $H_1$ be two maximizers. The first variation \eqref{eq:firstvariation} only uses maximality and thus applies to $H_0$. Together with the general Brunn--Minkowski inequality, it gives
\[
  M^{\dualexp}\VC(K)^{\rootexp}
  \leq \VC(H_0[j],K)\leq M m_\mu(K)
\]
for every $K\in\Kn$. Choosing $K=H_1$ both bounds now equal $M$. Now taking $K=H_1+s\,L$ in the first inequality and comparing right derivatives at $s=0$ using \eqref{eq:polynomial}, we obtain
\[
  \VC(H_1[j],L)\leq\VC(H_0[j],L)
\]
for every $L\in\Kn$. Interchanging $H_0$ and $H_1$ also gives the reverse inequality. Thus, using that differences of support functions are dense in $C(\Sn)$, $\SC(H_0,\cdot)=\SC(H_1,\cdot)$.

The equality of the mixed area measures is now sufficient for our purposes in both places where the proof of Theorem~\ref{thm:main} relies on uniqueness. If $K$ solves the mixed problem, then $m_\mu(K)=n\VC(K)>0$ and thus, as in Section~\ref{sec:variation}, $A=K/m_\mu(K)$ is a maximizer. This gives $\SC(H_\mu,\cdot)=\SC(A,\cdot)=nM\mu$, and the proof of \eqref{eq:defect} yields \eqref{eq:mixed} and the assertion about the solutions.

Furthermore, in Section~\ref{sec:parallel}, every limit point of $K^{(t)}$ as $t\to0^+$ is a maximizer at $0$. However, as shown above, $\VC(K[j],B^n)$ takes the same value at all such maximizers. Thus the argument following \eqref{eq:expansion} gives
\[
  F_\mu'(0^+)=(j+1)\VC(H_\mu[j],B^n)=\frac{j+1}{n}\SC(H_\mu,\Sn).
\]
The remainder of the proof is unchanged.

\subsection*{Acknowledgements}
The authors want to thank Georg C.\ Hofst\"atter, Mohammad N.\ Ivaki, and Jonas Knoerr for helpful comments and remarks. Jacopo Ulivelli was supported by the Austrian Science Fund (FWF):\ 10.55776/PAT3787224.


\vfill

\small

\noindent
\begin{minipage}[t]{0.48\textwidth}
	\raggedright
	\textsc{Fabian Mussnig}\\
	Mathematics Department\\
	University of Salzburg\\
	Hellbrunner Stra{\ss}e 34\\
	5020 Salzburg, Austria\\
	\href{mailto:fabian.mussnig@plus.ac.at}{\texttt{fabian.mussnig@plus.ac.at}}
\end{minipage}%
\hfill
\begin{minipage}[t]{0.48\textwidth}
	\raggedright
	\textsc{Jacopo Ulivelli}\\
	Institut f\"ur Diskrete Mathematik und Geometrie\\
	TU Wien\\
	Wiedner Hauptstra{\ss}e 8-10/1046\\
	1040 Wien, Austria\\
	\href{mailto:jacopo.ulivelli@tuwien.ac.at}{\texttt{jacopo.ulivelli@tuwien.ac.at}}
\end{minipage}

\end{document}